\documentclass[12pt]{amsart}
\usepackage[T1]{fontenc}
\usepackage[utf8]{inputenc}
\usepackage{lmodern}
\usepackage{amsmath,amssymb,amsthm,mathtools,dsfont}
\usepackage[a4paper,margin=30mm]{geometry}
\usepackage{booktabs,tabularx,array}
\usepackage{needspace}
\usepackage[hidelinks]{hyperref}
\usepackage{xcolor}
\newtheorem{theorem}{Theorem}[section]
\newtheorem{proposition}[theorem]{Proposition}
\newtheorem{lemma}[theorem]{Lemma}
\newtheorem{corollary}[theorem]{Corollary}
\theoremstyle{definition}
\newtheorem{definition}[theorem]{Definition}
\theoremstyle{remark}
\newtheorem{remark}[theorem]{Remark}
\numberwithin{equation}{section}
\newcommand{\CP}{\mathds{C}{\rm P}}
\newcommand{\CH}{\mathds{C}{\rm H}}
\newcommand{\C}{\mathds{C}}
\newcommand{\R}{\mathds{R}}
\newcommand{\Z}{\mathds{Z}}
\newcommand{\ddbar}{\partial\bar\partial}
\newcommand{\FS}{\mathrm{FS}}

\title[Radial curves and projective immersions]{Radial holomorphic curves and projective immersions of K\"ahler manifolds}
\author[C. Arezzo]{Claudio Arezzo}
\address{The Abdus Salam International Centre for Theoretical Physics,\newline Strada Costiera 11, 34151 Trieste, Italy}
\email{arezzo@ictp.it}
\author[S. Huang]{Shaosai Huang}
\address{Kspectra Research Inc., Toronto, ON, M2N 0G3, Canada}
\email{arthur.foxie.huang@kspectra.ai}
\author[A. Loi]{Andrea Loi}
\address{Dipartimento di Matematica e Informatica, Universit\`a di Cagliari, Via Ospedale 72, 09124 Cagliari, Italy}
\email{loi@unica.it}
\author[G. Placini]{Giovanni Placini}
\address{Dipartimento di Matematica e Informatica, Universit\`a di Cagliari, Via Ospedale 72, 09124 Cagliari, Italy}
\email{giovanni.placini@unica.it}
\author[M. Zedda]{Michela Zedda}
\address{Dipartimento di Scienze Matematiche, Fisiche e Informatiche, Universit\`a di Parma, Parco Area delle Scienze 53/A, 43124 Parma, Italy}
\email{michela.zedda@unipr.it}
\date{}
\begin{document}
\begin{abstract}
We establish an obstruction to local K\"ahler immersions into finite- or infinite-dimensional complex projective space that applies to every positive rescaling of a K\"ahler metric. The criterion concerns the analytic continuation of the potential along a radial holomorphic curve.  Applications include the Taub–NUT metrics and several families of complete Ricci-flat metrics on vector bundles, including those of Calabi and Candelas–de la Ossa. Within the Hwang–Singer scalar-flat ALE family, we show that the Burns–Simanca metric is the unique member admitting a projectively induced positive rescaling. We also exclude every positive rescaling of every non-flat Gibbons–Hawking metric with finitely many centres, ALE or ALF, in every compatible complex structure, and of all non-flat Stenzel metrics on the complexifications of compact rank-one symmetric spaces. Finally, we extend these obstructions to complex space forms of arbitrary curvature with at least one finite signature index.
\end{abstract}
\maketitle
\tableofcontents

\section{Introduction and statement of the main results}
\label{sec:intro}
A K\"ahler metric $g$ on a complex manifold $M$ is called projectively induced if every point of $M$ has a
neighbourhood $U$ with a holomorphic map $f\colon U\to\CP^N$, $N\in\Z_{\geq 0}\cup\{\infty\}$, such that
$f^*g_{\FS}=g|_U$.
For a connected K\"ahler manifold $(M,\omega)$ this is guaranteed by the existence of a single point with the same property \cite{Calabi1953}.

A basic question in the theory of projectively induced K\"ahler metrics is
how projective inducibility behaves under rescaling. Given a K\"ahler
metric $\omega$, we ask for which $c>0$ the metric $c\omega$ is projectively
induced. In the compact case when the immersion is global the admissible
scales are necessarily discrete. A global projective immersion forces the
K\"ahler class of $c\omega$ to be integral, up to the fixed normalization
of the Fubini--Study form, so the ray $\{c[\omega]:c>0\}$ can meet the
integral lattice only discretely. The basic example is the Fubini--Study
metric on $\CP^n$, for which $c\omega_{\FS}$ is projectively induced
precisely when $c\in\Z_{>0}$, through the Veronese embeddings.

In the non-compact case this cohomological quantization could disappear
and the dependence on the scale can be much less rigid. For example every
positive multiple of the flat metric on $\C^n$ is projectively induced
into $\CP^\infty$. In principle,
each multiple of a K\"ahler metric could behave differently. For example,
for an irreducible bounded symmetric domain endowed with its Bergman
metric, the admissible rescalings are governed by the Wallach set
(see \cite{LoiZeddaKE} and also \cite{DiScalaIshiLoi} for the homogeneous
case), and---in rank greater than one---this set has both a finite discrete
part and a continuous half-line. This contrast makes it natural to seek
criteria that determine the whole set of admissible scales without treating
each value of $c$ separately.

Calabi's resolvability criterion \cite{Calabi1953} gives an algebraic
characterization of local projective inducibility in terms of the positivity
of an infinite coefficient matrix. In principle it can therefore be used to
test each rescaled metric $c\omega$ separately. For the rescaling problem,
however, this direct approach rapidly becomes impractical. One must find a
negative coefficient or minor for each value of $c$, and in concrete
non-compact examples the first obstruction may occur at progressively
higher order as the scale varies. Consequently, obtaining an obstruction valid for every positive scale by direct coefficient calculations can be difficult. This phenomenon has been observed for example for the Taub--NUT
metric in \cite{LoiZeddaZuddasTN}.

The first main result of this paper gives a uniform obstruction designed
precisely to overcome this difficulty and treat all positive multiples at
once. The idea is to restrict the metric to a holomorphic curve on which the induced metric admits a potential of the form \(\Phi(|w|^2)\) ({\em radial holomorphic curve} in the following).
Along such a curve, the relevant entries of Calabi's matrix become the
coefficients of a one-variable power series, and if a positive multiple of the
metric is projectively induced, these coefficients must be non-negative.

\begin{theorem}\label{thm:main}
Let $(M,\omega)$ be a real-analytic K\"ahler manifold admitting a radial
holomorphic curve with potential $\Phi$. If $\Phi$ extends analytically
along the positive real axis whereas $\Phi'$ has no single-valued
meromorphic continuation to $\C$, then no positive multiple of $\omega$
admits a local K\"ahler immersion into $\CP^N$, for any $N\leq\infty$.
\end{theorem}

We apply Theorem~\ref{thm:main} to families of manifolds with significant
curvature properties. The case of Ricci-flat K\"ahler metrics is of
particular interest. In \cite{Hulin}, Hulin proved that compact
K\"ahler--Einstein submanifolds of $\CP^N$, for finite $N$, have strictly
positive Einstein constant. Notice that for compact manifolds restricting
to finite dimensional ambient space involves no loss of generality, since a compact K\"ahler submanifold of $\CP^\infty$ is contained in some $\CP^N$ of finite dimension. In contrast, the non-compact case is more
flexible and we have both examples of K\"ahler submanifolds of finite
dimensional complex projective spaces, and submanifolds of $\CP^\infty$
not contained in any finite dimensional $\CP^N\subset \CP^\infty$. In \cite{ArezzoLiLoi}, Arezzo, Li and Loi exclude
global K\"ahler immersions of complete non-compact Ricci-flat manifolds
into finite-dimensional projective space. The conjecture that every
projectively induced Ricci-flat K\"ahler metric is flat appeared in
\cite{LoiSalisZuddas}, where the authors proved it for radial K\"ahler
metrics under a stability assumption. Subsequently the stability assumption
has been removed in \cite{ALPZradial}, and it has been verified for several
other classes, including Calabi's Ricci-flat metrics
\cite{LoiZeddaZuddasCalabi} and K\"ahler cones over regular complete
Sasakian manifolds \cite{MariniTardiniZedda}. In general, the conjecture
remains open. The scalar-flat case has a different feature, as shown for
example by the Burns--Simanca metric on the blow-up of $\mathds C^2$ at the origin, which is proven to be projectively
induced in \cite{CannasAgheduLoi,LoiSalisZuddas}.

These two curvature classes therefore provide complementary settings in
which to test the uniform obstruction.

\begin{theorem}\label{thm:applications}
For each of the following metrics, no positive multiple admits a local
K\"ahler immersion into $\CP^N$ for any $N\leq\infty$:
\begin{enumerate}
\item[\rm(i)] the Taub--NUT metric $\omega_m$ on $\C^2$, for every $m>0$;
\item[\rm(ii)] the Candelas--de la Ossa Ricci-flat metrics;
\item[\rm(iii)] Calabi's Ricci-flat metrics on canonical bundles over compact
positive K\"ahler--Einstein manifolds of positive dimension;
\item[\rm(iv)] the Pando Zayas--Tseytlin metrics on
$K_{\CP^1\times\CP^1}$, with arbitrary positive zero-section scales;
\item[\rm(v)] van Coevering's metrics on $K_X$, for a
positive-dimensional flag variety $X$, in arbitrary invariant K\"ahler
classes;
\item[\rm(vi)] the Achmed-Zade--Bykov metrics on
$(K_X^{1/k})^{\oplus k}$ over the positive-dimensional $SU(m)$ flag
manifolds in their construction, whenever the root exists and $k\geq2$;
\item[\rm(vii)] the Hwang--Singer scalar-flat ALE metric on
$\mathcal O_{\CP^{n-1}}(-k)$, for every $n\geq2$ and $k\geq1$ with
$(n,k)\neq(2,1)$;
\item[\rm(viii)] the Hwang--Singer scalar-flat metric $\omega_\beta$ on $\C^{n+1}$
associated with $\beta<0$;
\item[\rm(ix)] Calabi's hyperk\"ahler metric on $T^{*1,0}\CP^n$, $n\geq1$,
in the standard complex structure;
\item[\rm(x)] Cifarelli's rank-two Type-2 Ricci-flat metric on
$\mathcal O_{\CP^1}(-1)^{\oplus2}$ specified in
Section~\ref{subsec:cifarelli};
\item[\rm(xi)] every non-flat Gibbons--Hawking metric with
finitely many centres, namely the ALE metrics with at least two
distinct centres and the ALF metrics (Taub--NUT and multi-Taub--NUT),
in any compatible complex structure;
\item[\rm(xii)] the Stenzel Ricci-flat non-flat metrics on the
complexifications of compact rank-one symmetric spaces.
\end{enumerate}
\end{theorem}

For Taub--NUT metrics, in \cite{LoiZeddaZuddasTN} Loi--Zedda--Zuddas  excluded projective immersions of $c\,\omega_m$
when $m>c/2$, and conjectured that $c\,\omega_m$ is not projectively induced for any $m>0$ and $c>0$;
Theorem~\ref{thm:applications}(i) settles this conjecture, and item (xi) extends it to every compatible complex structure of the Taub--NUT metric.
The non-inducibility in (iii), and hence that of the
Eguchi--Hanson metric, was proved in \cite{LoiZeddaZuddasCalabi}.
The bundle examples in (iv)--(vi) also include bases which are not
K\"ahler--Einstein.

The scalar-flat ALE metrics obtained from the Hwang--Singer momentum
construction \cite{HwangSinger} are $U(n)$-invariant and exhibit a
different phenomenon. Within this family one recovers the Burns--Simanca
metric on the blow-up of $\mathds C^2$ at the origin, which is projectively induced precisely when rescaled by an integral factor
\cite{CannasAgheduLoi,LoiSalisZuddas}, and in \cite{CristoforiZedda} it
was characterized within the Hwang--Singer family on
$\mathcal O_{\CP^1}(-k)$ as the only projectively induced metric.
For the metrics on $\C^{n+1}$, Cristofori--Zedda already excluded
projective immersion of every positive multiple
\cite[Theorem~1]{CristoforiZedda}; case (viii) gives another proof within
the present framework. For the line-bundle family they characterized
projective inducibility at the original scale
\cite[Theorem~2]{CristoforiZedda}, while all-scale non-inducibility of the
Eguchi--Hanson member was known from \cite{LoiZeddaZuddasCalabi}. For the Ricci-flat members of this family, Cristofori--Zedda observed that the lowest-order fibre coefficient in Calabi's criterion already rules out a range of small multiples \cite[Lemma~1 and Remark~6]{CristoforiZedda}.
Our projective contribution for the other line-bundle members is the
exclusion of every positive multiple. In particular, for every $n\ge3$ no positive multiple of Burns--Simanca's scalar-flat metric on the blow-up of
$\C^n$ at the origin is projectively induced, in contrast with the case $n=2$. 

For the bundle examples, the scalar circle fixes the zero section and every complex line in a fibre gives a radial holomorphic curve. In Proposition~\ref{cor:moment-pole}, we derive from Theorem~\ref{thm:main} a criterion in terms of the momentum profile on such a line: if the metric is defined along the entire fibre line and the profile is rational but not polynomial, no positive multiple of the metric is locally projectively induced. The existence of an entire fibre line guarantees analytic continuation of the radial potential along the positive real axis, while a finite pole of the momentum profile produces a branch point of the derivative of the potential. For the Ricci-flat bundle ansatz of Section \ref{sec:bundles}, Proposition \ref{lem:bundle-profile} excludes every positive rescaling even when the metric is defined only near the zero section, provided that the base is not Ricci-flat.

The Gibbons--Hawking examples fit the same one-variable obstruction.
For every compatible complex structure, the circle-fibration preimage of
an outward ray from a suitably chosen centre defines a radial holomorphic
curve. For the ALE metrics with at least two centres, and for
all the ALF metrics, the induced potential satisfies
the hypotheses of Theorem~\ref{thm:main}, yielding non-inducibility for
every positive rescaling and every compatible complex structure.
In the ALE case the derivative of the potential is algebraic and
non-rational. In the ALF case it is transcendental, and we use instead
that the squared radial coordinate of the curve, as a function of its
moment coordinate, is real analytic and not injective on the whole real
line. In the ALE two-centre case, this includes the known non-inducibility of the
Eguchi--Hanson metric in its resolution complex structure
\cite{LoiZeddaZuddasCalabi}.

Stenzel metrics were investigated in \cite{ZeddaStenzel}, where the metrics
on the complexifications of $\CP^n$ and $\mathds H {\rm P}^n$ were shown not to
be projectively induced when rescaled by a factor $0<c\leq1$. Our result
gives a uniform treatment of the Stenzel metrics on the complexifications
of all compact rank-one symmetric spaces and excludes every positive
rescaling.

Although we focus on projective immersions, the same method also excludes
local K\"ahler immersions into complex space forms of arbitrary curvature
whenever at least one signature index is finite. This restriction is sharp,
since every real-analytic K\"ahler metric admits local immersions into
such spaces when both indices are infinite. We treat the indefinite case
in the last section.

The paper is organized as follows. In Section~\ref{sec:calabi}, after recalling Calabi's criterion and its one-variable reduction, we prove Theorem~\ref{thm:main}. Section~\ref{sec:bundles} treats the bundle
applications through the common fibre-line construction.
Sections~\ref{sec:gh} and~\ref{sec:stenzel} contain the Gibbons--Hawking
and Stenzel arguments, respectively. Finally, in Section~\ref{sec:other}
we extend our results to complex space forms of arbitrary curvature and
signature.

\section{Calabi's criterion on a radial holomorphic curve and the proof of Theorem \ref{thm:main}}\label{sec:calabi}
We recall only the part of Calabi's theory needed below. For this part we
refer the reader to \cite{Calabi1953} and to \cite[Ch.~2]{LoiZeddaBook}
for details and further results. Let $(M,\omega)$ be a real-analytic
K\"ahler manifold and let $p\in M$. If $\Phi$ is a K\"ahler potential
near $p$ and $\widetilde\Phi(z,\bar u)$ denotes its analytic continuation
to a neighbourhood of the diagonal of $M\times\overline M$, the diastasis
of $\omega$ centred at $p$ is
\begin{equation}\label{eq:diastasis}
D_p(z,\bar z)=\widetilde\Phi(z,\bar z)+\widetilde\Phi(p,\bar p)
-\widetilde\Phi(z,\bar p)-\widetilde\Phi(p,\bar z),
\end{equation}
and in local coordinates centred at $p$ it has an expansion
\[
D_p(z,\bar z)=\sum_{\alpha,\beta}d_{\alpha\beta}z^\alpha\bar z^\beta
\]
with no purely holomorphic or anti-holomorphic terms.

In an affine chart centred at the origin, the Fubini--Study diastasis on
$\CP^N$ is $D_{\FS}(w)=\log(1+\sum_{j=1}^N|w_j|^2)$. Thus the matrix
relevant to projective immersion is the coefficient matrix of $e^{D_p}-1$,
as shown by Calabi's criterion:
\begin{theorem}[Calabi \cite{Calabi1953}]\label{thm:calabi}
A real-analytic K\"ahler manifold $(M,\omega)$ admits a local K\"ahler
immersion of a neighbourhood of $p\in M$ into $\CP^N$, $N\leq\infty$,
if and only if the Hermitian matrix $(c_{\alpha\beta})$ defined by
\begin{equation}\label{eq:calabi-matrix}
e^{D_p}-1=\sum_{\alpha,\beta}c_{\alpha\beta}z^\alpha\bar z^\beta
\end{equation}
is positive semidefinite of rank at most $N$.
\end{theorem}

\begin{definition}\label{def:radial-curve}
We say that $(M,\omega)$ admits a radial holomorphic curve with potential $\Phi$ if there exist an open set $\Omega\subseteq\C$ with $0\in\Omega$, a holomorphic immersion $\gamma:\Omega\to M$, and a real-analytic real-valued function $\Phi$ defined on an interval containing $0$, such that $\Phi(|z|^2)$ is a K\"ahler potential for $\gamma^*\omega$ near $z=0$, that is $\omega|_{\gamma(\Omega)}=\frac i2\partial\bar \partial \Phi$.
\end{definition}

The following proposition guarantees the existence of a radial holomorphic
curve in a special case.
\begin{proposition}\label{prop:fixed-point-curve}
Let $(M,\omega)$ be a real-analytic K\"ahler manifold carrying a
holomorphic isometric $S^1$-action and let $p\in M$ be a point fixed by
this action. Assume that the isotropy representation on $T_pM$ has a
non-zero weight. Then $M$ admits a radial holomorphic curve.
\end{proposition}
\begin{proof}
Let $\phi$ be a real-analytic K\"ahler potential for $\omega$ around $p$,
defined on an $S^1$-invariant domain (to obtain an $S^1$-invariant domain
take a sufficiently small geodesic ball centred at $p$ contained in the
domain of $\phi$). For $e^{i\theta}\in S^1$ let $a_\theta$ denote the
action. Since $S^1$ acts by holomorphic isometries, $a_\theta^*\omega=\omega$
and $\phi\circ a_\theta$ is also a K\"ahler potential for $\omega$ around
$p$. Taking the average
\[
\varphi(q):=\frac{1}{2\pi}\int_0^{2\pi}\phi(a_\theta q)\,d\theta
\]
we obtain a K\"ahler potential which is also $S^1$ invariant:
\[
\frac{i}{2}\ddbar\frac{1}{2\pi}\int_0^{2\pi}\phi(a_\theta q)\,d\theta
=\frac{1}{2\pi}\int_0^{2\pi}a_\theta^*\omega\,d\theta=\omega,
\qquad \varphi(a_\beta q)=\varphi(q).
\]
By the holomorphic linearization theorem (see, for instance,
\cite[Lemma~2.2]{TolmanWatts}), there exist neighbourhoods $U$ of $p$ and
$V$ of $0\in T_pM$, and an $S^1$-equivariant biholomorphism $F:U\to V$
with $F(p)=0$, such that the $S^1$-action on $V$ coincides with the
isotropy representation. After shrinking $U$ if necessary, we may assume
that $U$ is contained in the domain of $\varphi$. In coordinates adapted
to the weight decomposition, the action takes the form
\[
e^{i\theta}\cdot(z_1,\ldots,z_n)
=(e^{im_1\theta}z_1,\ldots,e^{im_n\theta}z_n),
\]
where $m_1,\ldots,m_n\in\Z$. Since the isotropy representation has a
nonzero weight, there exists an index $j$ such that $m_j\neq0$. Then,
denoting by $e_j$ the $j$-th coordinate vector,
$e^{i\theta}\cdot e_j=e^{im_j\theta}e_j$.
For small enough $\epsilon>0$, consider the holomorphic curve
\[
\gamma:\Delta_\epsilon\longrightarrow M,\qquad
\gamma(w)=F^{-1}(we_j),\qquad
\Delta_\epsilon=\{w\in\C:|w|<\epsilon\}.
\]
Observe that $\gamma$ is a holomorphic immersion, in fact
$\gamma'(w)=d(F^{-1})_{we_j}(e_j)\neq0$ throughout the chosen disc,
because $F^{-1}$ is a biholomorphism, and $\gamma(0)=p$. Then
\[
e^{i\theta}\cdot\gamma(w)=\gamma(e^{im_j\theta}w).
\]
Since $\varphi$ is $S^1$-invariant,
\[
\varphi(\gamma(w))=\varphi(e^{i\theta}\cdot\gamma(w))
=\varphi(\gamma(e^{im_j\theta}w)).
\]
Since $m_j\neq0$, the map $S^1\to S^1$, $e^{i\theta}\mapsto
e^{im_j\theta}$, is surjective. Therefore $\varphi\circ\gamma$ is rotation
invariant. Since it is real analytic, it admits an expansion
$\varphi(\gamma(w))=\sum_{r,s\geq0}c_{rs}w^r\bar w^s$, and rotation
invariance gives
\[
\sum_{r,s\geq0}c_{rs}e^{i(r-s)\beta}w^r\bar w^s
=\sum_{r,s\geq0}c_{rs}w^r\bar w^s
\]
for every $\beta$. Hence $c_{rs}=0$ whenever $r\neq s$. It follows that
\[
\varphi(\gamma(w))=\sum_{r\geq0}c_{rr}|w|^{2r}=\Phi(|w|^2)
\]
for some real-analytic function $\Phi$. Thus $\gamma$ is a radial
holomorphic curve with potential $\Phi$, as wished.
\end{proof}

For a radial potential, Calabi's matrix is diagonal. Restricting to a radial
holomorphic curve therefore gives the following necessary condition.
\begin{lemma}\label{lem:nonnegative}
Assume that $(M,\omega)$ admits a radial holomorphic curve with potential
$\Phi$. Assume that there exists a local K\"ahler immersion into $\CP^N$ of a neighbourhood of $\gamma(0)$ and that
$e^{\Phi(x)}=\sum_{j\geq0}a_jx^j$, then $a_j\geq0$ for all $j\geq0$.
\end{lemma}
\begin{proof}
If $\omega$ is projectively induced then so is $\gamma^*\omega$, and
Calabi's criterion (Theorem~\ref{thm:calabi} above) implies that the matrix
of coefficients of $e^{D(x)}-1$ is positive semidefinite, where $D(x)$ is
the diastasis of the induced metric on the curve centred at the origin.
Since $D(x)=\Phi(x)-\Phi(0)$, we have
$e^{D(x)}-1=e^{-\Phi(0)}e^{\Phi(x)}-1$ and the positive-degree
coefficients of $e^D-1$ are positive multiples of those of $e^\Phi$.
Since the coefficient matrix of $e^D-1$ is diagonal, its positive
semidefiniteness implies $a_j\geq0$ for every $j\geq1$
($a_0=e^{\Phi(0)}>0$).
\end{proof}

For a holomorphic germ $f$ at the origin, we denote by $R(f)\in(0,+\infty]$
the radius of convergence of its Taylor series and by
\[
\rho_+(f)=\sup\{r>0:f\text{ continues analytically along }[0,r]\}.
\]
Since $f$ is holomorphic on the disc of radius $R(f)$, one always has
\begin{equation}\label{eq:radius-bound}
R(f)\leq\rho_+(f).
\end{equation}
We have the following:

\begin{proposition}\label{prop:pringsheim}
Let $(M,\omega)$ be a real-analytic K\"ahler manifold admitting a radial
holomorphic curve with potential $\Phi$. If $\omega$ admits a local
K\"ahler immersion into $\CP^N$ for some $N\leq\infty$, then
\[
R(e^\Phi)=\rho_+(e^\Phi).
\]
\end{proposition}
\begin{proof}
By \eqref{eq:radius-bound} it suffices to prove
$\rho_+(e^\Phi)\leq R(e^\Phi)$. There is nothing to prove if the radius
is infinite. Otherwise, Lemma~\ref{lem:nonnegative} shows that all
positive-degree Taylor coefficients of $e^\Phi$ are non-negative. Since a
power series with non-negative coefficients and finite radius of convergence
$R<\infty$ has a singularity at $R$ (see e.g. \cite[Theorem~IV.6]{FlajoletSedgewick}), then $x=R(e^\Phi)$ is a singularity, and the desired
inequality follows.
\end{proof}
In other words, Proposition~\ref{prop:pringsheim} states that for a projectively induced metric a dominant singularity cannot lie strictly closer to the origin than the first obstruction on the positive real axis. In particular,
if the germ $e^\Phi$ admits analytic continuation along the straight segment $[0,z_0)$ but not through its endpoint $z_0$, where $z_0\in\C\setminus\R_{\geq0}$ and $|z_0|<\rho_+(e^\Phi)$, then $R(e^\Phi)\leq|z_0|<\rho_+(e^\Phi)$. Hence, by Proposition~\ref{prop:pringsheim}, \(\omega\) admits no local K\"ahler immersion into \(\CP^N\), for any \(N\leq\infty\).

We can now prove Theorem~\ref{thm:main}.
\begin{proof}[Proof of Theorem~\ref{thm:main}]
Fix $c>0$ and suppose that $c\omega$ is projectively induced. Since $\Phi$
continues analytically along the positive real axis,
Proposition~\ref{prop:pringsheim} applied to $c\omega$ gives
\[
R(e^{c\Phi})=\rho_+(e^{c\Phi})=+\infty.
\]
Hence the germ $e^{c\Phi}$ extends to an entire function. Since
\[
\Phi'=\frac1c\frac{(e^{c\Phi})'}{e^{c\Phi}}
\]
near the origin, its logarithmic derivative provides a single-valued
meromorphic continuation of $\Phi'$ to $\C$, contradicting the hypothesis.
\end{proof}

\section{Applications to fibre bundles}\label{sec:bundles}
In this section we deal with the families $(i)$--$(x)$ of Theorem \ref{thm:applications}, that share a common description as fibre bundles. We begin by applying Proposition \ref{prop:fixed-point-curve} to construct a radial holomorphic curve, and then derive from Theorem~\ref{thm:main} a criterion in terms of the momentum profile (see Proposition \ref{cor:moment-pole} below).

Let \(E\to X\) be a holomorphic vector bundle endowed with a real-analytic Kähler metric \(\omega\), defined near the zero section and invariant under the scalar circle action \(\xi\mapsto e^{i\theta}\xi\). 
The scalar circle fixes the zero section, and the construction in the proof of Proposition \ref{prop:fixed-point-curve} applies directly in a local bundle trivialization. More precisely, for every \(p\in X\) and every \(\xi_0\in E_p\setminus\{0\}\), the map \(\gamma(w)=w\xi_0\) defines a radial holomorphic curve near \(w=0\), and taking the average of a local Kähler potential over the circle and restricting it to \(\gamma\) gives a potential of the form \(\Phi(|w|^2)\).

Along the curve \(\gamma(w)=w\xi_0\), write \(w=\sqrt{x}\,e^{i\theta}\), where \(x=|w|^2>0\) and \(\theta\) has period \(2\pi\).
Then
$$
\gamma^*\omega =\frac12\bigl(\Phi'(x)+x\Phi''(x)\bigr)\,dx\wedge d\theta,
$$
and we define the moment map
\begin{equation}\label{momentmaptau}
\tau(x)=\tau_0+\frac12x\Phi'(x),
\end{equation}
that is
\begin{equation}
\gamma^*\omega=d\tau\wedge d\theta,
\qquad 
d\tau=-\iota_{\partial_\theta}(\gamma^*\omega),\qquad \tau(0)=\tau_0.\nonumber
\end{equation}
Furthermore, $|dw|^2=\frac1{4x}dx^2+ xd\theta^2$ implies
\begin{equation}\label{eq:ggamma}
\gamma^*g=\left(\Phi'(x)+x\Phi''(x)\right)\left(\frac1{4x}dx^2+ xd\theta^2\right).
\end{equation}
Let $x=x(\tau)$ be the inverse of $\tau$ around $\tau_0$, and define the momentum profile
\begin{equation}\label{eq:moment-identities}
\varphi(\tau):=g|_{\gamma}(\partial_\theta,\partial_\theta)=\left(\Phi'(x)+x\Phi''(x)\right)x.
\end{equation}
Equation \eqref{eq:ggamma} then reads
\begin{equation}\label{eq:curve-momentum-metric}
\gamma^*g=\frac{d\tau^2}{\varphi(\tau)}+
\varphi(\tau)\,d\theta^2,
\end{equation}
and since $x(\tau_0)=0$ and by positivity of the metric $\Phi'(0)>0$, we get 
\begin{equation}\label{eq:moment-smooth}
\varphi(\tau_0)=0,\qquad \varphi'(\tau_0)=2.
\end{equation}
The definitions \eqref{momentmaptau}--\eqref{eq:moment-smooth} only use the radial form of the potential, and apply verbatim to any radial holomorphic curve.

Theorem~\ref{thm:main} yields the following criterion:
\Needspace{12\baselineskip}
\begin{proposition}
    \label{cor:moment-pole}
Let \((E,\omega)\) be a holomorphic vector bundle endowed with a real-analytic K\"ahler metric invariant under fibrewise circle multiplication. Assume that \(\omega\) is defined along an entire fibre line and that the corresponding momentum profile \(\varphi\) is a rational function which is not a polynomial.
Then no positive multiple of the ambient metric admits a local
K\"ahler immersion into $\CP^N$, for any $N\leq\infty$.
\end{proposition}

\begin{proof}
We verify the hypotheses of Theorem~\ref{thm:main}.
Since the restricted metric is real analytic and radial on
the whole complex line, its coefficient
$\Phi'(x)+x\Phi''(x)$ extends real analytically to
$[0,+\infty)$. The identity
\[
\Phi'(x)=\frac{1}{x}\int_0^x (\Phi'(t)+t\Phi''(t))\,dt
\]
then shows that $\Phi$ extends analytically along
$[0,+\infty)$ (the apparent singularity at $x=0$ is removable).

Since $\varphi$ is rational and not a polynomial, it has
a finite pole $\tau_c\neq\tau_0$, of order $m\geq1$.
We can choose a path from $\tau_0$ to $\tau_c$ avoiding
all other zeros and poles of $\varphi$.

Consider the local inverse $x=x(\tau)$. By \eqref{eq:moment-smooth} we get
$$
\varphi(\tau)=2(\tau-\tau_0)+O\left((\tau-\tau_0)^2\right),
$$
that implies
$$
\frac2{\varphi(\tau)}=\frac{1}{\tau-\tau_0}+O\left(1\right)
$$
and the difference 
$$
\frac2{\varphi(\tau)}-\frac{1}{\tau-\tau_0}
$$
extends holomorphically through $\tau_0$. Since
\begin{equation}\label{dlog}
\frac{d\log x}{d\tau} =\frac{2}{\varphi(\tau)},
\end{equation}
we obtain
$$
\frac{d}{d\tau}\log \frac{x}{\tau-\tau_0} =\frac{2}{\varphi(\tau)}-\frac{1}{\tau-\tau_0}
$$
that integrated gives
\begin{equation}\label{eq:moment-coordinate}
x(\tau)=C(\tau-\tau_0)
\exp\left(\int_{\tau_0}^{\tau}
\left(\frac{2}{\varphi(t)}-\frac{1}{t-\tau_0}\right)dt\right),
\qquad C>0,
\end{equation}
where the integrand is holomorphic at $\tau_0$. Thus $x$ is holomorphic there and $x'(\tau_0)=C\neq0$.  

At $\tau_c$, the function $2/\varphi$ has a zero
of order $m$. Hence $x$ extends holomorphically
through $\tau_c$, with $x_c=x(\tau_c)\neq0$, and
\[
x-x_c=A(\tau-\tau_c)^{m+1}
+O\bigl((\tau-\tau_c)^{m+2}\bigr),
\qquad A\neq0.
\]
Consequently, the inverse branch satisfies
\[
\tau(x)-\tau_c
=B(x-x_c)^{1/(m+1)}
+O\bigl((x-x_c)^{2/(m+1)}\bigr),
\qquad B\neq0.
\]
By \eqref{momentmaptau}
$$
\Phi'(x)=\frac{2(\tau(x)-\tau_0)}{x}=\frac{2(\tau_c-\tau_0)}{x}+\frac{2B}{x_c}(x-x_c)^{1/(m+1)}+O\left((x-x_c)^{2/(m+1)}\right).
$$
The first term is holomorphic near $x_c$, since $x_c\neq0$, and $2B/x_c\neq 0$, hence $\Phi'$ has a branch point at $x_c$ and therefore admits no single-valued meromorphic continuation to $\C$.
The conclusion follows from Theorem~\ref{thm:main}.
\end{proof}

\subsection{Proof of $(i)$ of Theorem \ref{thm:applications}: The Taub--NUT metrics}\label{subsec:tn}

The Taub--NUT metrics introduced by LeBrun in \cite{LeBrun} form a one-parameter
family $\omega_m$, $m\geq 0$, of complete Ricci-flat K\"ahler metrics
on $\C^2$. In complex coordinates $(z_1,z_2)$, and up to a
fixed positive normalization irrelevant to the all-scale statement,
they admit the K\"ahler potential
\[
\Phi_m(u,v)=u^2+v^2+m(u^4+v^4),
\]
where $u$ and $v$ are implicitly determined by
\[
|z_1|=e^{m(u^2-v^2)}u,
\qquad
|z_2|=e^{m(v^2-u^2)}v.
\]
For $m=0$ the metric is flat, whereas for $m>0$ it is Ricci-flat
and non-flat.

We apply Proposition~\ref{cor:moment-pole} to the holomorphic fibre line
$\gamma(z)=(z,0)$, viewing $\C^2$ as a trivial line bundle
over the $z_2$-axis. Along this curve $v=0$; setting $x=|z|^2$,
we have
\[
x=u^2 e^{2mu^2},
\qquad
\Phi_m(x)=u^2+mu^4.
\]
Differentiation gives
$$
\frac{du^2}{dx}=e^{-2mu^2}(1+2mu^2)^{-1},\quad \Phi'_m(x)=e^{-2mu^2},\quad  x\Phi_m'(x)=u^2.
$$
Hence the moment
coordinate is
\[
\tau=\frac{u^2}{2},\qquad \tau_0=0,
\]
so that $x=2\tau e^{4m\tau}$ and by \eqref{dlog}, the momentum profile is
\[
\varphi(\tau)
=\frac{2\tau}{1+4m\tau},
\]
which is rational with a simple pole at $\tau_c=-1/(4m)<0$, so Proposition~\ref{cor:moment-pole} applies.

\subsection{Proof of $(ii)$--$(vi)$ of Theorem \ref{thm:applications}: Ricci-flat metrics on radial bundles}\label{subsec:radial-bundles}
We consider a real-analytic K\"ahler base $(X,g_X,\omega_X)$ of complex
dimension $n$ and a holomorphic line bundle $L\to X$ such that
$L^{\otimes k}\simeq K_X$, where $k\geq1$ (here $K_X$ denotes the canonical bundle, i.e. $K_X=\Lambda^n(T^{1,0}X)^*$). The metric \(\omega_X\) induces a Hermitian metric on \(K_X\), that is $||\cdot||_{K_X}^2=(\det g_X)^{-1}|\cdot|^2$, which in turn induces a Hermitian metric on \(L\) through the isomorphism \(L^{\otimes k}\simeq K_X\). Choose a holomorphic frame $e(z)$ for $L$ such that $e^{\otimes k}$ corresponds to $\eta=dz_1\wedge\dots\wedge dz_n$ under the given
isomorphism, and observe that $||e^{\otimes k}||_{K_X}^2=||e||_L^{2k}=\det g_X^{-1}$. On a fibre $E_z$ of $E:=L^{\oplus k}$ each vector is uniquely written in the form $(\xi_1e(z),\dots, \xi_ke(z))$, thus its squared norm is
\[
s=\sum_{j=1}^k||\xi_je(z)||^2_L=\det g_X^{-1/k}|\xi|^2,\qquad \xi=(\xi_1,\ldots,\xi_k).
\]
The radial ansatz asks for a K\"ahler metric whose K\"ahler potential is given by
\begin{equation}\label{eq:bundle-potential}
\Phi(z,\xi)=\psi(z)+F(s),
\end{equation}
where $\psi$ is a local K\"ahler potential for $\omega_X$ and $F$ is independent of the base point and real analytic at zero.
Subtracting a constant and dilating the fibre coordinates, we normalize
$F(0)=0$ and $F'(0)=1$. Denote by $\rho_X=-i\partial\bar\partial\log\det g_X$ the Ricci form of
$\omega_X$.

\begin{lemma}\label{lem:fibre-degree}
In the above setting, let $\omega$ be a K\"ahler metric given by
\eqref{eq:bundle-potential} near the zero section. For $c>0$, write
\[
e^{cF(s)}=\sum_{m\geq0}f_{c,m}s^m.
\]
If $c\omega$ is locally projectively induced near $(p,0)$, then
$f_{c,m}\geq0$ for every $m$, and
\[
2c\,\omega_X+\frac{m}{k}\rho_X\geq 0\quad\text{at }p
\]
whenever $m\geq1$ and $f_{c,m}>0$.
\end{lemma}
\begin{proof}
Choose holomorphic normal coordinates centred at $p$, with the
corresponding frame of $L$, and take $\psi$ to be the diastasis of
$\omega_X$ at $p$. Then $\det g_X(p)=1$,
$\partial\log\det g_X(p)=0$, and $\Phi$ is the diastasis of
$\omega$ at $(p,0)$. Since
\[
e^{c\Phi}-1=e^{c\psi}-1+
\sum_{m\geq1}f_{c,m}e^{c\psi}(\det g_X)^{-m/k}|\xi|^{2m},
\]
the diagonal entry of Calabi's matrix indexed by $\xi_1^m$ is
$f_{c,m}$, while the principal submatrix indexed by
$z_1\xi_1^m,\ldots,z_n\xi_1^m$ is
\[
f_{c,m}\left(c\psi_{a\bar b}
-\frac{m}{k}\partial_a\partial_{\bar b}\log\det g_X\right)_{a,b=1}^n(p).
\]
By Theorem~\ref{thm:calabi}, both are positive semidefinite.
Since $f_{c,0}=1$ and
$\omega_X=\frac i2\partial\bar\partial\psi$, the conclusion follows.
\end{proof}

\begin{proposition}\label{lem:bundle-profile}
In the above setting, assume that $X$ is connected and that
$\omega_X$ is not Ricci-flat. Let $\omega$ be a Ricci-flat
K\"ahler metric  on a neighbourhood of the zero section of $L^{\oplus k}$ described locally by the K\"ahler potential \eqref{eq:bundle-potential}.
Then $c\omega$ is not locally projectively induced for any $c>0$.
\end{proposition}
\begin{proof}
Fix a point $p\in X$ such that $\rho_X(p)\neq0$,
and denote by $\lambda_1,\ldots,\lambda_n$ the eigenvalues of
$\rho_X$ with respect to $\omega_X$ at $p$.
Choose holomorphic normal coordinates at $p$, together with a local
holomorphic frame $e$ of $L$ compatible with $L^{\otimes k}\simeq K_X$,
so that $\|e^{\otimes k}\|^2=\|e\|^{2k}=(\det g_X)^{-1}$ and
the associated connection form vanishes at $p$, i.e.
$\partial\log\|e\|^2(p)=-\frac1k\partial\log\det g_X(p)=0$.
Since
\[
\frac{\partial s}{\partial\bar z_b}
=-\frac{s}{k}\frac{\partial\log\det g_X}{\partial\bar z_b},
\]
we have
\[
\frac{\partial s}{\partial\bar z_b}(p)=0,\qquad
\frac{\partial^2s}{\partial z_a\partial\bar z_b}(p)
=-\frac{s}{k}
\frac{\partial^2\log\det g_X}{\partial z_a\partial\bar z_b}(p),
\]
and we get at $(p,\xi)$
\[
\frac{\partial^2\Phi}{\partial z_a\partial\bar z_b}
=\psi_{a\bar b}
-\frac{sF'(s)}{k}
\frac{\partial^2\log\det g_X}{\partial z_a\partial\bar z_b}.
\]
Thus, in an orthonormal basis with respect to $\omega_X$ that
diagonalizes $\rho_X$, the horizontal block has eigenvalues
$1+\lambda_j sF'(s)/(2k)$.
Furthermore, from
\[
\frac{\partial s}{\partial\bar\xi_\beta}
=(\det g_X)^{-1/k}\xi_\beta,\qquad
\frac{\partial^2s}{\partial\xi_\alpha\partial\bar\xi_\beta}
=(\det g_X)^{-1/k}\delta_{\alpha\beta},
\]
it follows that the vertical block has entries
\[
\frac{\partial^2\Phi}{\partial\xi_\alpha\partial\bar\xi_\beta}
=\left(F'(s)\delta_{\alpha\beta}
+F''(s)(\det g_X)^{-1/k}\xi_\beta\bar\xi_\alpha\right)
(\det g_X)^{-1/k},
\]
and thus its eigenvalues are $(\det g_X)^{-1/k}F'$ with
multiplicity $k-1$, and $(\det g_X)^{-1/k}(F'+sF'')$ with
multiplicity one. Set
\[
y(s):=sF'(s),\qquad
P(t)=\prod_{j=1}^n\left(1+\frac{\lambda_j}{2k}t\right).
\]
Since the mixed horizontal--vertical derivatives vanish at $(p,\xi)$,
the preceding computations give
\[
\det g(p,\xi)=P(y)(F')^{k-1}y'
=P(y)\left(\frac{y}{s}\right)^{k-1}y'.
\]
Ricci-flatness implies that the logarithm of this expression is
pluriharmonic. Since it is radial and smooth on the fibre, it must
be constant there. The determinant equals $1$ at the zero section,
by the normalization $F'(0)=1$. Thus
\[
P(y)\left(\frac{y}{s}\right)^{k-1}y'=1,
\]
and hence $P(y)y^{k-1}\,dy=s^{k-1}\,ds$. Integrating gives
\[
s^k=k\int_0^y P(t)t^{k-1}\,dt=:Q_k(y).
\]

Fix a fibre direction over $p$, normalized so that the squared norm
on the line is $s=|w|^2=x$. Its potential is $\Phi(x)=F(x)$ up to
a constant. By \eqref{momentmaptau}, $\tau=y/2$, $\tau_0=0$, and
its momentum profile is
\begin{equation}\label{eq:bundle-momentum-profile}
\varphi(\tau)
=\frac{Q_k(2\tau)}{(2\tau)^{k-1}P(2\tau)}.
\end{equation}
Since $\rho_X(p)\neq0$, at least one $\lambda_j$ is nonzero,
and hence $P$ is nonconstant.
By the definition of $Q_k$, the numerator in
\eqref{eq:bundle-momentum-profile} has degree one higher than the
denominator. Therefore, if $\varphi$ were a polynomial, it would
be linear. Since $\varphi(0)=0$ and $\varphi'(0)=2$, we would have
$\varphi(\tau)=2\tau$, or equivalently
\[
Q_k(y)=y^kP(y).
\]
Differentiating and using $Q_k'(y)=ky^{k-1}P(y)$, we obtain
\[
y^kP'(y)=0,
\]
contradicting the fact that $P$ is nonconstant.
Thus $\varphi$ is rational but not a polynomial. 

Fix $c>0$ and suppose that $c\omega$ is locally projectively
induced. If some $\lambda_j<0$, Lemma~\ref{lem:fibre-degree} gives
$f_{c,m}=0$ for $m>2ck/|\lambda_j|$. Thus $e^{cF}$ is a polynomial and
\[
y(s)=\frac{s}{c}\frac{(e^{cF(s)})'}{e^{cF(s)}}
\]
is a nonconstant rational function. Since $Q_k(y(s))=s^k$, it has
no finite poles, hence it is a polynomial. This contradicts
$\deg Q_k=k+\deg P>k$.

If all $\lambda_j\geq0$, then $P(y)>0$ for $y\geq0$ and $Q_k$
is strictly increasing from zero to infinity. Hence $Q_k(y(s))=s^k$
extends $y$, and therefore $F$, real analytically to $[0,+\infty)$.
As in the proof of Proposition~\ref{cor:moment-pole}, a finite pole
of $\varphi$ gives a branch point of $F'$. The conclusion follows
from Theorem~\ref{thm:main}.
\end{proof}
\begin{remark}
When $\omega_X$ is Ricci-flat, the determinant computation gives
$P=1$ and $y^k=s^k$. The normalization therefore yields $y=s$
and $F(s)=s$. The induced Hermitian metric on $L$ is flat, so
in a local unitary parallel holomorphic frame the potential becomes
\[
\Phi(z,\xi)=\psi(z)+|\xi|^2.
\]
Thus $\omega$ is locally the K\"ahler product of $(X,\omega_X)$
with flat $\mathds C^k$. For every $c>0$, the metric $c\omega$
is locally projectively induced if and only if $c\omega_X$ is.
Necessity follows by restriction to the zero section, while
sufficiency follows by taking the Segre product of a local
projective immersion of $c\omega_X$ with a projective immersion
of the flat fibre at the same scale.
In particular, $\omega$ is flat if and only if $\omega_X$ is flat.
\end{remark}
\begin{remark}
The local statement applies, for example, to the hyperbolic metric
\[
\omega_X=-\frac i2\partial\bar\partial\log(1-|z|^2)
\]
on the unit ball $\mathds B^n$. The Ricci-flat equation above has a
real-analytic solution near the zero section of $K_{\mathds B^n}$,
but positivity of the horizontal block bounds $y$, and hence $s$.
Thus the metric cannot extend to the whole bundle.
Every $c\omega_X$ is projectively induced, since
$(1-|z|^2)^{-c}$ has nonnegative coefficients, whereas
Proposition~\ref{lem:bundle-profile} excludes every positive
multiple of the total metric.
\end{remark}

We briefly describe the complete metrics to which Proposition~\ref{lem:bundle-profile} applies.

\subsubsection{Calabi's canonical-bundle metrics.}
Let $(X,\omega_X)$ be a compact K\"ahler--Einstein manifold of positive
dimension with positive Einstein constant. Calabi's construction
\cite{Calabi1979} on $K_X$ is the case $k=1$ of
\eqref{eq:bundle-potential}, with all the eigenvalues $\lambda_j$ equal
and positive. Proposition~\ref{lem:bundle-profile} recovers the
non-inducibility of every positive multiple, already proved in
\cite{LoiZeddaZuddasCalabi}.

\subsubsection{The Candelas--de la Ossa metric.}
In \cite{CandelasDeLaOssa}, Candelas and de la Ossa construct a
one-parameter family $\omega_a$, $a>0$, of complete Ricci-flat K\"ahler
metrics on the small resolution of the conifold
\[
\mathcal C=\{w\in\C^4:w_1^2+w_2^2+w_3^2+w_4^2=0\}.
\]
The resolution is $\mathcal O_{\CP^1}(-1)\oplus
\mathcal O_{\CP^1}(-1)$. On a standard bundle chart with coordinates
$(U,Y;\lambda)$, set
\[
\sigma=|U|^2+|Y|^2,\qquad \Lambda=1+|\lambda|^2,
\qquad r^2=\sigma\Lambda.
\]
The metric can be described by the K\"ahler potential
\begin{equation}\label{eq:conifold-potential}
K_a=F_a(r^2)+4a^2\log\Lambda,
\qquad y^3+6a^2y^2=r^4,\qquad y=r^2F_a'(r^2),
\end{equation}
with the branch $y>0$ for $r^2>0$.
This metric is an instance of the ansatz \eqref{eq:bundle-potential}, with $X=\CP^1$, $L=\mathcal O(-1)$ and $k=2$, after a constant dilation of the fibre coordinates.
The metric on the zero section is a positive multiple
of the Fubini--Study metric, so its Ricci form has
a positive constant eigenvalue. Thus all the
hypotheses of Proposition~\ref{lem:bundle-profile} are satisfied, and the conclusion follows.

\subsubsection{Pando Zayas--Tseytlin metrics.}
These metrics \cite{PandoZayasTseytlin} are defined on
$K_{\CP^1\times\CP^1}$; their canonical-bundle description with
independently scaled zero-section factors is recorded in
\cite[Section~2]{AchmedZadeBykov}. Write
\[
\omega_X=a_1\omega_{\FS}\oplus a_2\omega_{\FS},\qquad a_1,a_2>0.
\]
In regular bundle coordinates their potential has the form
\eqref{eq:bundle-potential}, with $k=1$ and, up to a constant fibre dilation,
\[
\psi=a_1\log(1+|z_1|^2)+a_2\log(1+|z_2|^2).
\]
The eigenvalues of $\rho_X$ with respect to $\omega_X$
are $4/a_1$ and $4/a_2$. Since $k=1$, we have
\[
P(y)=\left(1+\frac{2y}{a_1}\right)
     \left(1+\frac{2y}{a_2}\right).
\]
Thus $s=Q_1(y)$ becomes
\[
s=y+\left(\frac{1}{a_1}+\frac{1}{a_2}\right)y^2
+\frac{4}{3a_1a_2}y^3.
\]

Proposition~\ref{lem:bundle-profile} applies for arbitrary positive $a_1,a_2$,
including unequal scales.

\subsubsection{The metrics of van Coevering and Achmed-Zade--Bykov.}
Van Coevering \cite[Theorem~1.1 and Section~3]{vanCoevering} constructs
complete Ricci-flat metrics on $K_X$ over a flag variety in arbitrary
invariant K\"ahler classes. Achmed-Zade and Bykov
\cite[Sections~3.2--3.3]{AchmedZadeBykov} construct such metrics on
$(K_X^{1/k})^{\oplus k}$ over the $SU(m)$ flag manifolds in their
construction, whenever the root exists and $k\geq2$.
We take $X$ positive-dimensional in both cases.
The Ricci form of any invariant K\"ahler metric on a
flag variety is positive and has constant eigenvalues
with respect to the metric.
Both constructions have the form \eqref{eq:bundle-potential} in regular
fibre coordinates. Their invariant Hermitian norm on the canonical root
differs from the norm induced by $\omega_X$ only by a positive constant,
which is absorbed by a fibre dilation. Thus
Proposition~\ref{lem:bundle-profile} applies.

In rank one, when the zero-section
metric is K\"ahler--Einstein, one recovers Calabi's metric; the additional
cases include invariant classes with non-Einstein zero-section metrics.

\subsection{Proof of $(vii)$ of Theorem \ref{thm:applications}: Hwang--Singer scalar-flat ALE metrics}\label{subsec:hs-ale}
Let $n\geq2$ and $k\geq1$. The Hwang--Singer momentum construction
\cite{HwangSinger}, applied to the positive line bundle
$\mathcal O_{\CP^{n-1}}(k)$, gives a complete scalar-flat K\"ahler metric
on $\mathcal O_{\CP^{n-1}}(-k)$.

Recall that the complement of the zero section is biholomorphic to
$(\C^n\setminus\{0\})/\Z_k$, where $\Z_k$ acts by scalar
multiplication. Writing $s=|z|^2$ on its covering, let $F_{n,k}(s)$ be a
radial potential for the lifted metric. After a positive homothety, the
function $y(s)=sF_{n,k}'(s)$ satisfies
\begin{equation}\label{eq:hs-ale-ode}
sy'(s)=\frac{P_{n,k}(y(s))}{y(s)^{n-1}},\qquad
P_{n,k}(y)=y^n+(k-n)y+n-k-1,
\end{equation}
and the zero section corresponds to $y=1$. On a fibre line the squared
holomorphic fibre coordinate is $x=C s^k$, for some $C>0$, and hence
\[
\frac{d\log x}{dy}=\frac{k y^{n-1}}{P_{n,k}(y)}.
\]
Normalize the metric by a further positive homothety so that the moment
coordinate on this line is $\tau=y$, with $\tau_0=1$. Its profile for
the primitive circle of period $2\pi$ is then
\begin{equation}\label{eq:hs-ale-profile}
\varphi_{n,k}(\tau)=\frac{2}{k}
\bigl(\tau+(k-n)\tau^{2-n}+(n-k-1)\tau^{1-n}\bigr),
\qquad \tau>1.
\end{equation}
Thus $\varphi_{n,k}(1)=0$ and $\varphi_{n,k}'(1)=2$, consistently with
\eqref{eq:moment-smooth}. All these homotheties are harmless because we
consider every positive rescaling.

We apply Proposition~\ref{cor:moment-pole} to a fibre line. 
If $k\neq n-1$, then $P_{n,k}(0)=n-k-1\neq0$, and
\eqref{eq:hs-ale-profile} has a pole of order $n-1$ at $\tau=0$.
If $k=n-1$, then
\[
P_{n,n-1}(\tau)=\tau(\tau^{n-1}-1),
\]
and the profile has a pole of order $n-2$ at zero whenever $n\geq3$.
In each case, Proposition \ref{cor:moment-pole} applies.

For $(n,k)=(2,1)$, the profile is $\varphi_{2,1}(\tau)=2(\tau-1)$.
Thus the induced metric on a fibre line is flat and gives no obstruction.
This is the Burns--Simanca metric, which is projectively induced.
The case $(n,k)=(2,2)$ is Eguchi--Hanson, while $k=n$ gives Calabi's
Ricci-flat metric on $K_{\CP^{n-1}}$.

\subsection{Proof of $(viii)$ of Theorem \ref{thm:applications}: Hwang--Singer scalar-flat metrics on \texorpdfstring{$\C^{n+1}$}{C(n+1)}}
\label{subsec:hs-trivial}
Let $n\geq1$ and $\beta<0$. The Hwang--Singer momentum construction
\cite{HwangSinger}, applied to the trivial line bundle over $\C^n$
endowed with its flat metric, gives a complete scalar-flat K\"ahler metric
$\omega_\beta$ on $\C^{n+1}$. In coordinates $(z,\xi)\in\C^n\times\C$,
a K\"ahler potential away from $\xi=0$ is
\[
K_\beta(z,\xi)=\|z\|^2+4f\left(\frac12
\log\bigl(|\xi|^2e^{-\frac\beta2\|z\|^2}\bigr)\right),
\]
where
\begin{equation}\label{profilecn}
    \tau=f'(t),\qquad f''(t)=\varphi(\tau),\qquad
\varphi(\tau)=\frac{2\tau}{(1-\beta\tau)^n}.
\end{equation}
The metric extends smoothly across $\xi=0$.

Consider the fibre line
$\gamma(\zeta)=(0,\ldots,0,\zeta)$.
By \eqref{profilecn}, its momentum profile is rational and has a pole at
$\tau_c=1/\beta$.
The conclusion follows from Proposition~\ref{cor:moment-pole}.

\subsection{Proof of $(ix)$ of Theorem \ref{thm:applications}: Calabi's hyperk\"ahler metrics}\label{subsec:calabi-hk}
Calabi \cite{Calabi1979} constructed a complete hyperk\"ahler metric on
$T^{*1,0}\CP^n$. We consider the standard complex structure of this
holomorphic cotangent bundle, in which the zero section is a complex
submanifold. A complex line in a cotangent fibre gives a radial
holomorphic curve.

Fix a point of the base and a nonzero covector in its cotangent fibre.
Calabi's potential is the sum of a base potential and a function of the
squared cotangent norm. After a positive homothety and a constant dilation
of the coordinate on the line spanned by this covector, the restricted
potential is
\begin{equation}\label{eq:calabi-hk-potential}
\Phi(x)=\sqrt{1+x}-\log(1+\sqrt{1+x})-1+\log2,
\qquad x=|w|^2.
\end{equation}
Its derivative is $\Phi'(x)=1/(2(1+\sqrt{1+x}))$. Thus
\[
\tau=\frac{x\Phi'(x)}2=\frac{\sqrt{1+x}-1}{4},
\qquad x=8\tau(2\tau+1),
\]
and \eqref{eq:moment-identities} gives
\begin{equation}\label{eq:calabi-hk-profile}
\varphi(\tau)=\frac{2\tau(2\tau+1)}{4\tau+1}.
\end{equation}
Since $\varphi$ has a pole at $\tau_c=-1/4$,
Proposition~\ref{cor:moment-pole} applies.

\subsection{Proof of $(x)$ of Theorem \ref{thm:applications}: Cifarelli's Type-2 metric}\label{subsec:cifarelli}
Cifarelli's construction \cite{Cifarelli} gives a complete Ricci-flat
K\"ahler metric $\omega_{\mathrm{Cif}}$ on
$\mathcal O_{\CP^1}(-1)\oplus\mathcal O_{\CP^1}(-1)$ with volume
growth of order $R^5$. In the notation of that construction, the rank-two
Type-2 data are
\begin{equation}\label{eq:cifarelli-data}
\alpha_1=-1,\qquad \alpha_2=1,\qquad q(t)=2,\qquad
F_1(t)=F_2(t)=2(t-t^{-1}).
\end{equation}
The base form is $2\omega_{\FS}$ in our convention. These functions
satisfy the Ricci-flat equation and the smooth-end conditions
\[
F_j'+t^{-1}F_j=4=2q,\qquad
F_1(-1)=F_2(1)=0,\qquad F_1'(-1)=F_2'(1)=4.
\]
Their signs are negative on $(-\infty,-1)$ and positive on $(1,+\infty)$,
respectively.

Let $\xi_1\in(-\infty,-1)$ and $\xi_2\in(1,+\infty)$ be the
separation variables, and put
$p_{nc}(t)=(t-\xi_1)(t-\xi_2)$. The nonnegative moment coordinates of
the two fibre circles are $\mu_j=-\frac12p_{nc}(\alpha_j)$. Fix a
point of the base. The first coordinate line in its fibre is the
holomorphic curve $\mu_2=0$, corresponding to $\xi_2=1$. On this curve
put $\xi_1=-1-u$, $u\geq0$. Then $\mu_1=u$.

If $\tau_1,\tau_2$ are angular coordinates conjugate to
$\sigma_1=\xi_1+\xi_2$, $\sigma_2=\xi_1\xi_2$, the primitive
generator of the noncollapsed circle is
$-\frac12(\partial_{\tau_1}+\partial_{\tau_2})$. Denote its angle by
$\theta$, with period $2\pi$. Restriction of the metric in
\cite[equation~(2.2)]{Cifarelli} gives
\begin{equation}\label{eq:cifarelli-curve}
g_{\mathrm{Cif}}|_\gamma
=\frac{u+1}{2u}\,du^2+\frac{2u}{u+1}\,d\theta^2,
\qquad \gamma^*\omega_{\mathrm{Cif}}=du\wedge d\theta.
\end{equation}
Indeed, $F_1(-1-u)=-2u(u+2)/(u+1)$ and
$\xi_1-\xi_2=-(u+2)$ give the radial coefficient. The stated primitive
generator gives the angular coefficient, and
$\sigma_1=-u$, $\sigma_2=-1-u$ give the K\"ahler form.

Thus $\tau=u$, $\tau_0=0$, and
\[
\varphi(\tau)=\frac{2\tau}{1+\tau},
\]
which has a pole at $\tau_c=-1$, so
Proposition~\ref{cor:moment-pole} gives the conclusion.

\section{Gibbons--Hawking metrics}\label{sec:gh}
For $k\geq0$ and $\kappa\geq0$, let $a_0,\ldots,a_k\in\R^3$ be distinct points, called
the centres, and consider the harmonic function
\[
V:\R^3\setminus\{a_0,\ldots,a_k\}\longrightarrow\R_{>0},
\qquad V(q)=\kappa\mathbin{+}\frac12\sum_{j=0}^k\frac1{|q-a_j|}.
\]
The Gibbons--Hawking construction \cite{GibbonsHawking} associates with
$V$ a complete hyperk\"ahler metric on a four-dimensional manifold
$M$, given away from the fixed points of the circle action by
\[
g=Vg_{\R^3}+\frac1V\eta^2,
\]
where $\eta$ is a connection one-form on the corresponding principal
$S^1$-bundle over $\R^3\setminus\{a_0,\ldots,a_k\}$. Observe that
away from the fixed points, $M$ is an $S^1$-fibration over
$\R^3\setminus\{a_0,\ldots,a_k\}$, and the circle action is
tri-holomorphic; its fixed points project precisely to the centres
$a_0,\ldots,a_k$.
For $\kappa=0$ the metric is ALE, and it is flat if and only if
$k=0$. For $\kappa>0$ it is ALF: it is the Taub--NUT metric for $k=0$
and a multi-Taub--NUT metric for $k\geq1$. Thus the metric is non-flat
exactly when $\kappa>0$ or $k\geq1$, which we assume from now on.

The following argument begins with an arbitrary direction $u$ and proves
the required obstruction in $I_u$ directly. In particular, it treats
collinear and non-collinear configurations, including two centres,
and both the ALE and the ALF metrics, in a
single proof. Theorem~\ref{thm:applications}(xi) then follows from
Theorem~\ref{thm:main}.

\begin{lemma}\label{lem:gh-curve}
Let $\kappa\geq0$, let $a_0,\ldots,a_k\in\R^3$ be distinct, with $k\geq1$
if $\kappa=0$, and fix any
$u\in S^2$. For the compatible complex structure
$I_u=u_1I+u_2J+u_3K$, the corresponding Gibbons--Hawking manifold
contains an invariant holomorphic curve through a circle fixed point,
biholomorphic to $\C$, with a globally defined radial coordinate $w$.
Its radial K\"ahler potential $\Phi(\rho)$, $\rho=|w|^2$, extends
real-analytically along $[0,\infty)$, and $\Phi'$ has no single-valued meromorphic
continuation to $\C$.
\end{lemma}
\begin{proof}
Choose $a_0$ among the centres so that $\langle a_0,u\rangle$ is maximal,
and put $q(x)=a_0+xu$ for $x\geq0$. If another centre $a_j$ lay on this
ray, then $a_j=a_0+xu$ with $x>0$ and
$\langle a_j,u\rangle>\langle a_0,u\rangle$, a contradiction. Thus
the open ray avoids every centre, even when several centres share the same
maximal projection. Let $\mu:M\to\R^3$ be the Gibbons--Hawking
projection, and let $C_u$ be the preimage of the open ray together with
the fixed point over $a_0$. The Gibbons--Hawking expression for $I_u$
sends the horizontal lift of $u$ to the vertical circle generator, up to
positive metric factors and the consistent choice of orientation
(see, e.g., \cite{LotayOliveira}). Hence the tangent plane of $C_u$ is
$I_u$-invariant. The standard smooth extension at a centre makes $C_u$
an embedded $I_u$-holomorphic curve at its fixed point as well.

Trivialize the circle bundle along the open ray so that $\eta=d\tau$,
where $\tau$ has period $2\pi$. The induced metric and K\"ahler form are
\[
g_{C_u}=V(q(x))\,dx^2+V(q(x))^{-1}d\tau^2,
\qquad \omega_{C_u}=dx\wedge d\tau.
\]
Define $s$ by $ds=V(q(x))\,dx$ and set $w=e^{s+i\tau}$,
$\rho=|w|^2=e^{2s}$. The sign of $\tau$ is chosen so that $w$ is
holomorphic. Then
\begin{equation}\label{eq:gh-coordinate}
\frac{d\log\rho}{dx}=2V(q(x)),\qquad
\rho'(x)=2V(q(x))\rho(x)>0.
\end{equation}
Near $x=0$ we have $2V(q(x))=x^{-1}+h(x)$, with $h$ real analytic.
Consequently $\rho(x)=C_0x(1+O(x))$, $C_0>0$. The smooth fixed-point
model for the circle action shows that $w$ extends across the added point
as a holomorphic coordinate, with $w=0$ there. We will see below that
$\rho(x)\to\infty$ as $x\to\infty$, so $w$ identifies $C_u$
biholomorphically with $\C$.

For $j\geq1$ write $a_j-a_0=c_ju+v_j$, where
$c_j=\langle a_j-a_0,u\rangle\leq0$, $v_j\perp u$. Distinctness of
the centres implies $c_j<0$ whenever $|v_j|=0$. Therefore
\[
2V(q(x))=2\kappa\mathbin{+}\frac1x+
\sum_{\substack{1\leq j\leq k\\|v_j|=0}}\frac1{x-c_j}
+\sum_{\substack{1\leq j\leq k\\|v_j|>0}}
\frac1{\sqrt{(x-c_j)^2+|v_j|^2}}.
\]
Integrating \eqref{eq:gh-coordinate} gives, for some $C>0$,
\begin{equation}\label{eq:gh-product}
\rho(x)=Cx\,e^{2\kappa x}
\prod_{\substack{1\leq j\leq k\\|v_j|=0}}(x-c_j)
\prod_{\substack{1\leq j\leq k\\|v_j|>0}}
\left(x-c_j+\sqrt{(x-c_j)^2+|v_j|^2}\right).
\end{equation}
All factors in the products are positive and real analytic for $x\geq0$.
They are increasing, and so is $e^{2\kappa x}$, hence
$\rho(x)\to\infty$ as $x\to\infty$.
Together with \eqref{eq:gh-coordinate}, this proves that
$\rho:[0,\infty)\to[0,\infty)$ is strictly increasing and has a
real-analytic inverse $x=x(\rho)$ throughout the half-line.

A radial potential for $\omega_{C_u}=\frac{i}{2}\ddbar\Phi(\rho)$ is
\[
\Phi(\rho)=2\int_0^\rho\frac{x(t)}t\,dt,
\qquad \Phi'(\rho)=\frac{2x(\rho)}\rho.
\]
Indeed, $x(0)=0$, so the integrand is regular at the origin, and
$\rho\Phi'(\rho)=2x(\rho)$ gives $\omega_{C_u}=dx\wedge d\tau$.
The inverse-function argument above makes $\Phi$ real analytic along
the positive axis. It remains to show that $\Phi'$ has no
single-valued meromorphic continuation to $\C$.

Assume first that $\kappa=0$, so that $k\geq1$.
Formula \eqref{eq:gh-product} makes $\rho(x)$ algebraic and yields
$\rho(x)\sim C_\infty x^{k+1}$ as $x\to\infty$ for some $C_\infty>0$.
The inverse
is algebraic, since exchanging the two variables in a polynomial relation
for $\rho(x)$ gives one for $x(\rho)$. But
\[
x(\rho)\sim(\rho/C_\infty)^{1/(k+1)}
\qquad(\rho\longrightarrow+\infty),
\]
and $1/(k+1)$ is non-integral for $k\geq1$. A rational function has
integral order of growth at infinity, so $x(\rho)$ is non-rational.
Hence $\Phi'$ is algebraic and non-rational, indeed if
$\Phi'$ were rational, then $x(\rho)=\rho\Phi'(\rho)/2$ would be
rational. A single-valued meromorphic algebraic function on $\C$ is
rational, so $\Phi'$ has no such continuation.

Assume now that $\kappa>0$, and suppose that $\Phi'$ extends to a
single-valued meromorphic function on $\C$. Then so does
$\hat x(\rho):=\rho\Phi'(\rho)/2$, which coincides with $x(\rho)$ near
$\rho=0$, so that $\hat x(\rho(x))=x$ for small $x\geq0$.
Formula \eqref{eq:gh-product} defines $\rho$ as a real-analytic function
on all of $\R$, because every factor with $|v_j|>0$ is positive and real
analytic on $\R$. Thus $\hat x\circ\rho$ is meromorphic on a connected
neighbourhood of $\R$ in $\C$, and the identity theorem gives
$\hat x(\rho(x))=x$ for every $x\in\R$. In particular $\rho$ is
injective, hence strictly monotone, on $\R$. On the other hand
$\rho(0)=0$, and $\rho(x)\to0$ as $x\to-\infty$, since $e^{2\kappa x}$
decays exponentially while all the other factors in
\eqref{eq:gh-product} are bounded by polynomials in $|x|$. This is a
contradiction.

In both cases Theorem~\ref{thm:main}
thus applies to $(M,\omega_{I_u})$ and rules out a local K\"ahler
immersion of every positive multiple into every $\CP^N$, $N\leq\infty$.
Since $u$ was arbitrary from the start, the conclusion holds for all
compatible complex structures in one step.
\end{proof}

\begin{remark}\label{rmk:gh-taubnut}
For $\kappa>0$ and $k=0$ the metric is the Taub--NUT metric, which
is homothetic to LeBrun's metric $\omega_m$, $m>0$, in one of its
compatible complex structures \cite{LeBrun}. Here
$\rho(x)=Cxe^{2\kappa x}$, and $x(\rho)$ is a branch of the Lambert
function. Thus Lemma~\ref{lem:gh-curve} gives a second proof of
Theorem~\ref{thm:applications}(i), valid in every compatible complex
structure. For $\kappa>0$ the proof only uses that $\rho$ is real
analytic and not injective on $\R$. This is also the case for the
Gibbons--Hawking metrics of Anderson, Kronheimer and LeBrun
\cite{AndersonKronheimerLeBrun}, with infinitely many centres satisfying
$\sum_j|a_j|^{-1}<\infty$, and for their deformations by a constant
$\kappa>0$, provided that some centre has maximal height in the
direction $u$. We do not pursue this here.
\end{remark}

\section{Stenzel metrics}\label{sec:stenzel}
Let $M$ be a compact rank-one symmetric space and let $M^\C$ denote its
complexification. Stenzel \cite{Stenzel} constructed a complete
Ricci-flat K\"ahler metric on $M^\C$ whose K\"ahler potential depends
only on the rank-one radial variable.

We describe here what we need about the simply connected cases, that is
$S^d$, $d\geq2$, $\CP^n$, $\mathds H{\rm P}^n$, and $\mathds O{\rm P}^2$
(the one-dimensional spherical case is excluded, since the corresponding
Stenzel solution is flat). Let $d=\dim_\R M$. Stenzel's metrics are
described locally by a K\"ahler potential $f(N)$, where $N$ is a function
of the coordinates that depends on $M$ and $f$ satisfies the ODE
\[
N^{p/2}(f')^d(2N-1)
+2N^{1+p/2}(f')^{d-1}(N-1)f''=1.
\]
Let $p+q=d-1$. For the projective rank-one symmetric spaces, $p$ and $q$
are the multiplicities $m_1$ and $m_2$ of the simple restricted root and
its double, respectively. Thus
\[
(p,q)=(2n-2,1),\qquad (4n-4,3),\qquad (8,7)
\]
for $\CP^n$, $\mathds H{\rm P}^n$, and $\mathds O{\rm P}^2$, respectively.
In the spherical case the standard multiplicities are $(d-1,0)$.
After replacing the standard radial variable $T$ by $T=2t$, the equation
takes the same form with $(p,q)=(0,d-1)$.

Set $N=\cosh^2t$ and $\rho(t):=f(\cosh^2t)$ so that the ODE can be
written as
\begin{equation}\label{eq:stenzel-ode}
\rho''(t)(\rho'(t))^{d-1}
=C\sinh^pt\,\sinh^{d-1-p}(2t),\qquad C>0,
\end{equation}
(cf. \cite[Example~2.4]{BiquardDelcroix}).

The proof of Theorem~\ref{thm:applications}(xii) follows from Theorem~\ref{thm:main} through the next two Lemmata: we first prove that Stenzel metrics admit a radial holomorphic curve with a case by case argument, then show that their potentials satisfy the hypotheses of Theorem~\ref{thm:main}.

\begin{lemma}\label{lem:stenzel-curve}
Each simply connected complexification of a compact rank-one symmetric
space with its Stenzel metric admits a radial holomorphic curve with
potential $\Phi(|z|^2)=f(1+|z|^2)$.
\end{lemma}
\begin{proof}
We deal with each case separately.
\begin{enumerate}
\item $M=S^d$, $d\geq2$. The complexification is the affine quadric
\[
Q^d=\{Z\in\C^{d+1}:Z_0^2+\cdots+Z_d^2=1\}.
\]
Set $N_Q(Z)=\sum_{j=0}^d|Z_j|^2$. Then, with the normalization used
above, $N=(N_Q+1)/2$. Hence the radial holomorphic curve is
$\gamma(z)=(1,z,iz,0,\ldots,0)$.
\item $M=\CP^n$. In the affine coordinates $(z,w)$ of the
complexification used by Lee \cite{Lee}, the invariant function is
\[
N(z,w)=\frac{(1+\|z\|^2)(1+\|w\|^2)}{|1+z\cdot w|^2}.
\]
Thus the radial holomorphic curve is
$\gamma(z)=((z,0,\ldots,0),(0,\ldots,0))$.
\item $M=\mathds H{\rm P}^n$. Using again Lee's affine coordinates $(z,w)$
on the Grassmannian realization of the complexification, take
$\gamma(z)=((z,0,\ldots,0),(0,\ldots,0))$. In Lee's notation the
invariant is $N=A/|B|^2$. Along this curve one has $A=1+|z|^2$, $B=-1$,
and therefore $N(\gamma(z))=1+|z|^2$.
\item $M=\mathds O{\rm P}^2$. By \cite{Wolf}, $\mathds O{\rm P}^2$ contains a
totally geodesic copy of $\mathds H{\rm P}^2$. The adapted complex structure
restricts to the complexification of a totally geodesic submanifold
(see \cite{LempertSzoke}). Moreover, the rank-one radial coordinate $t$
restricts to the corresponding radial coordinate on $\mathds H{\rm P}^2$.
Hence the curve above for $\mathds H{\rm P}^2$, composed with the holomorphic
inclusion $(\mathds H{\rm P}^2)^\C\hookrightarrow(\mathds O{\rm P}^2)^\C$,
gives a radial holomorphic curve in $(\mathds O{\rm P}^2)^\C$.
\end{enumerate}
\end{proof}

\begin{lemma}\label{lem:stenzel}
The Stenzel Ricci-flat non-flat K\"ahler metric
on the complexification of a compact rank-one symmetric space admits a radial
holomorphic curve with potential $\Phi$ satisfying the hypothesis of Theorem \ref{thm:main}.
\end{lemma}
\begin{proof}
We prove the statement for the simply connected compact rank-one symmetric
spaces. The real-projective case follows from the Riemannian covering
$S^d\to\R{\rm P}^d$, $d\geq2$. Indeed, any local K\"ahler immersion of a
positive multiple of the Stenzel metric on the complexification of
$\R{\rm P}^d$ into $\CP^N$ would induce one of its pullback to the
corresponding spherical complexification, into the same target.

On the radial curve of Lemma~\ref{lem:stenzel-curve}, with $q=d-1-p$,
$$
\Phi'(x)=A\,(1+x)^{-1/2}R(x)^{1/d},\qquad R(x)=\int_0^1v^{d-1}(1+xv^2)^{\frac{q-1}2}\,dv,\qquad A>0.
$$
More precisely, integrating \eqref{eq:stenzel-ode}, and substituting $w=\sinh u=v\sinh t$, we obtain
$$
(\rho'(t))^d=dC\int_0^t\sinh^pu\,\sinh^q(2u)\,du=dC2^q\sinh^dt\;R(\sinh^2t).
$$
Hence $\rho'(t)=(dC2^q)^{1/d}\sinh t\,R(x)^{1/d}$ with $x=\sinh^2t$, and
$\Phi'(x)=\rho'(t)/\sinh2t=\frac12(dC2^q)^{1/d}R(x)^{1/d}/\cosh t$.

Observe that $R$ is holomorphic on $\C\setminus(-\infty,-1]$ and positive on $[-1,\infty)$, since
the integrand is positive for $0<v<1$ and integrable at $x=-1$, for $(q-1)/2\ge-1/2$. Hence $\Phi$ is real analytic on $[0,\infty)$, and $(1+x)^{1/2}\Phi'(x)\to A\,R(-1)^{1/d}\ne0$ as $x\to-1^+$. A meromorphic function cannot behave like $(1+x)^{-1/2}$, so $\Phi'$ has no single-valued meromorphic continuation, and Theorem~\ref{thm:main} applies.

For the projective rank-one symmetric spaces, \(R\) is explicitly given by the following polynomials: $R=1/(2n)$ for $\CP^n$, so $\Phi'=A'(1+x)^{-1/2}$ for every $n$;
$R=\frac1{4n}+\frac x{4n+2}$ for $\mathds H{\rm P}^n$; $R=\frac1{16}+\frac x6+\frac{3x^2}{20}+\frac{x^3}{22}$ for $\mathds O{\rm P}^2$. 
\end{proof}

\section{K\"ahler immersions into other complex space forms}
\label{sec:other}
We collect here the extensions of our results to complex space forms of
arbitrary curvature and signature.

For $b\in\R$ and $r,s\in\Z_{\geq0}\cup\{\infty\}$, denote by
$X_b^{r,s}$ the complex space form of constant holomorphic sectional
curvature $4b$ and complex signature $(r,s)$, where $r$ and $s$ count
the positive and negative directions, respectively. We refer to
\cite{BarrosRomero,Romero,Umehara} for indefinite complex space forms
and the related Calabi theory. In particular,
\[
X_{-1}^{N,0}=\CH^N,\qquad X_0^{N,0}=\C^N,\qquad X_1^{N,0}=\CP^N.
\]
The diastasis at the origin is
\[
D_b(u,v)=
\begin{cases}
\displaystyle\frac1b\log\left(1+b\left(
\sum_{j=1}^r|u_j|^2-\sum_{k=1}^s|v_k|^2\right)\right),&b\neq0,\\[6pt]
\displaystyle\sum_{j=1}^r|u_j|^2-\sum_{k=1}^s|v_k|^2,&b=0.
\end{cases}
\]
Accordingly, set
\[
E_b(f)=\begin{cases}(e^{bf}-1)/b,&b\neq0,\\ f,&b=0.\end{cases}
\]
In the positive-definite setting, Bochner's constructions \cite{Bochner}
give K\"ahler immersions
\[
\CH^N\longrightarrow \ell^2(\mathds C)\longrightarrow\CP^\infty.
\]
Thus a K\"ahler immersion into a hyperbolic space form yields one into a
flat space form, and a K\"ahler immersion into a flat space form yields
one into projective space. Since our non-immersion results hold for every
positive rescaling, they therefore exclude all positive-definite complex
space forms, of any curvature and finite or infinite dimension.

In the indefinite setting, allowing both signature
indices to be infinite gives universal local targets.
\begin{proposition}\label{prop:universal-target}
Every real-analytic K\"ahler manifold admits a local K\"ahler immersion
into $X_b^{\infty,\infty}$ for every $b\in\R$.
\end{proposition}
\begin{proof}
Calabi's local immersion theorem \cite{Calabi1953} gives
\[
D_p=\sum_j|f_j|^2-\sum_k|g_k|^2,
\]
where the holomorphic functions vanish at $p$ and both sums converge
locally. This proves the assertion for $b=0$.

For $b\neq0$, expand $E_b(D_p)$ and separate the positive and negative
terms. This gives holomorphic functions $F_\alpha$ and $G_\beta$,
vanishing at $p$, such that
\[
E_b(D_p)=\sum_\alpha|F_\alpha|^2-\sum_\beta|G_\beta|^2.
\]
For $b>0$, the signs are determined by the parity of the total degree in
the functions $g_k$; for $b<0$, positive terms correspond to odd total
degree in the functions $f_j$, and negative terms to even total degree.
Both families converge locally, as follows from the absolute convergence
of the exponential series with argument
\[
|b|\left(\sum_j|f_j|^2+\sum_k|g_k|^2\right).
\]
Consequently,
\[
D_p=\frac1b\log\left(1+b\left(
\sum_\alpha|F_\alpha|^2-\sum_\beta|G_\beta|^2\right)\right),
\]
which gives the required local K\"ahler immersion.
\end{proof}

Consequently, no real-analytic K\"ahler metric can be excluded from all
indefinite complex space forms. The relevant question is whether an
immersion exists with at least one signature index finite. Unlike the
positive-definite situation, passing between target geometries does not
in general preserve this condition, in fact the expansion above may produce
infinitely many terms of both signs even when the initial decomposition
has only finitely many terms of one sign. Thus projective non-immersion
alone does not exclude indefinite flat or hyperbolic immersions with a
finite index. These targets are instead treated directly by the same
Pringsheim argument.

\begin{proposition}\label{prop:other-targets}
Under the hypotheses of Theorem~\ref{thm:main}, for every $c>0$ and
every $b\in\R$, the K\"ahler manifold $(M,c\omega)$ admits no local
K\"ahler immersion into $X_b^{r,s}$ unless $r=s=\infty$.
\end{proposition}
\begin{proof}
Replace the exponential in the proof of Theorem~\ref{thm:main} by
$E_b(c\Phi)$. The coefficient comparison in Lemma~\ref{lem:nonnegative}
applies equally to this function. An immersion into $X_b^{r,s}$ forces
its diagonal coefficient matrix on the radial curve, in positive degrees,
to have at most $r$ positive and at most $s$ negative entries. This follows
from the representation of $E_b(cD_p)$ as a sum of $r$ squared moduli
minus a sum of $s$ squared moduli, since every finite principal submatrix
satisfies the corresponding signature bounds. Replacing the radial
diastasis $\Phi-\Phi(0)$ by $\Phi$ multiplies all positive-degree
coefficients by the positive constant $e^{bc\Phi(0)}$ when $b\neq0$,
and leaves them unchanged when $b=0$.

The logarithmic-derivative argument used in Theorem~\ref{thm:main} shows
that $E_b(c\Phi)$ cannot be entire when $b\neq0$, since
$1+bE_b(c\Phi)=e^{bc\Phi}$. For $b=0$, entire continuation of
$E_0(c\Phi)=c\Phi$ would make $\Phi'$ entire. Thus $E_b(c\Phi)$ has
finite convergence radius and continues analytically along the whole
positive real axis.

The argument used in the proof of Proposition \ref{prop:pringsheim} also excludes eventual non-negativity of the coefficients of \(E_b(c\Phi)\). Indeed, adding a suitable polynomial makes all coefficients nonnegative without changing either the radius of convergence or the singularities of the germ. Applying the same argument to \(-E_b(c\Phi)\) excludes eventual non-positivity. Hence infinitely many positive-degree coefficients have each sign, and both \(r\) and \(s\) must be infinite.
\end{proof}

Combining the preceding propositions gives the following extensions of
our main results.
\begin{corollary}\label{cor:other-targets}
Let $\omega$ be any metric listed in Theorem~\ref{thm:applications}.
For every $c>0$ and every $b\in\R$, the metric $c\omega$ admits a
local K\"ahler immersion into $X_b^{r,s}$ if and only if $r=s=\infty$.
For the Gibbons--Hawking metrics, this statement holds in every compatible
complex structure.
\end{corollary}
\begin{proof}
For items (i) and (vii)--(xii) the proofs verify the hypotheses of Theorem~\ref{thm:main} directly
(through Proposition~\ref{cor:moment-pole}, Lemma~\ref{lem:gh-curve} or Lemma~\ref{lem:stenzel}). For items
(ii)--(vi) all the eigenvalues $\lambda_j$ are positive, so the proof of Proposition~\ref{lem:bundle-profile} goes
through its second case, which also verifies them. Proposition~\ref{prop:other-targets} then excludes every
$X_b^{r,s}$ with $r$ or $s$ finite, and Proposition~\ref{prop:universal-target} gives existence when $r=s=\infty$.
\end{proof}

\subsection*{Acknowledgements}
Claudio Arezzo, Andrea Loi, Giovanni Placini and Michela Zedda are members
of GNSAGA of INdAM.

\subsection*{AI Disclosure}
During the preparation of this paper, AI tools assisted with
language editing, organization, and mathematical and computational checks.
The authors are responsible for the final mathematical content.

\end{document}